\documentclass{article}[15pt]
\usepackage{amsmath, epsfig,amssymb, multicol}
\usepackage[active]{srcltx}
\usepackage{epstopdf}
\usepackage{color}
\newtheorem{lemma}{Lemma}
\newtheorem{theorem}{Theorem}
\newtheorem{conjecture}{Conjecture}
\newtheorem{definition}{Definition}

\newtheorem{property}{Property}

\newcommand{\Zn}{\mathbb Z_n}
\begin{document}
\title{A proof of Snevily's rearrangement conjecture}

\author{
Yaoxiang Di\thanks{School of Mathematical Sciences, Anhui University, Hefei 230601, P. R. China. Email:
\texttt{dyxlgkk@stu.ahu.edu.cn}. Supported in part by the National Natural Science Foundation of China (No. 12471319) and Anhui
Provincial Department of Education Research Project (No.~2025AHGXZK50063).}
\and Xing Peng\thanks{Center for Pure Mathematics, School of Mathematical Sciences, Anhui University, Hefei 230601, P. R. China.
Email: \texttt{x2peng@ahu.edu.cn}. Supported in part by the National Natural Science Foundation of China (No. 12471319) and
Excellent University Research and Innovation Team in Anhui Province (No. 2025AHGXZK10041).}
}
\date{}

\maketitle
\begin{abstract}
 Let $n$ and $k$ be positive integers with $k<n$, and let $a_1,\ldots,a_k$ be a sequence of not necessarily distinct elements of $\mathbb Z_n$.   Snevily  (The Cayley Addition Table of $\mathbb Z_n$, {\it  Amer.~Math.~Monthly,} {\bf 106} (6)  (1999), 584--585) conjectured that there is a permutation $\pi \in S_k$  such that the elements $i+a_{\pi(i)}$ ($1 \leq i \leq k$) are pairwise distinct modulo $n$. Previously, K\'ezdy and Snevily verified this conjecture for the case $2k \leq n+1$. In this paper, we resolve this conjecture completely.




\end{abstract}

\section{Introduction}\label{sec:introduction}
Let $G=\{g_1,\ldots,g_n\}$ be a finite abelian group. The Cayley addition table is the Latin square
\[
L=(g_i+g_j)_{1\le i,j\le n}.
\]
A Latin transversal consists of $n$ entries occupying distinct rows and columns and having pairwise distinct values.
When $|G|$ is odd, the main diagonal $2g_1,2g_2,\ldots,2g_n$ is automatically a Latin transversal, since multiplication by $2$ is a bijection of $G$. This observation naturally leads to the question of whether a Latin transversal still exists after deleting an arbitrary equal number of rows and columns. Snevily \cite{Snevily1999} conjectured that every square submatrix of the Cayley addition table of an abelian group of odd order contains a Latin transversal. In terms of the row and column sets, this reads as follows.
\begin{conjecture}[Snevily, 1999] \label{conjecture1}
 Let $G$ be a finite abelian group of odd order. Given two $k$-element
sets $A=\{a_1,\ldots,a_k\}$ and $B=\{b_1,\ldots,b_k\}$
in $G$, there is a permutation $\pi \in S_k$ such that
\[
 b_1+a_{\pi(1)},\quad b_2+a_{\pi(2)},\quad\ldots,\quad b_k+a_{\pi(k)}
\]
are pairwise distinct.
\end{conjecture}
Alon~\cite{Alon} proved Conjecture \ref{conjecture1} for cyclic groups  of  odd prime order using the Combinatorial Nullstellensatz. This result was extended to cyclic groups of odd order by Dasgupta, K\'arolyi, Serra, and Szegedy~\cite{DKSS}. Note that the result from \cite{SY} implies Conjecture \ref{conjecture1} for $G=Z_n$ with odd $n$.
Arsovski~\cite{Arsovski} finally resolved  Conjecture \ref{conjecture1} for all abelian groups with odd order.

In the same paper \cite{Snevily1999}, Snevily proposed a related conjecture for cyclic groups of arbitrary order. In this variant, the selected rows are allowed to repeat, while the selected columns are required to be consecutive. More precisely, Snevily conjectured that, for every $1\le k<n$, every $k\times k$ matrix obtained from the Cayley addition table of $\mathbb Z_n$ by selecting $k$ rows with repetitions allowed and $k$ consecutive columns contains a Latin transversal. This conjecture was subsequently reformulated by K\'ezdy and Snevily \cite{KS} as a rearrangement problem stated as follows.
\begin{conjecture}[Snevily's rearrangement conjecture]\label{thm:main}
Let \(1\le k<n\). For every sequence \(a_1,\ldots,a_k\) of elements of
\(\Zn\), with repetitions allowed, there exists a permutation
\(\pi\in S_k\) such that
\[
  1+a_{\pi(1)},\quad 2+a_{\pi(2)},\quad\ldots,\quad k+a_{\pi(k)}
\]
are pairwise distinct in \(\Zn\).
\end{conjecture}

Snevily's rearrangement conjecture  admits an appealing
interpretation in terms of periodic juggling sequences, as
discussed by Graham~\cite{Graham}. In a schedule of period $n$,  a throw of height $a_{\pi(i)}$ at time $i$ lands in time slot $i + a_{\pi(i)} \mbox{ modulo } n$. If the conjecture is true, then it allows any $k<n$ prescribed heights to be arranged in consecutive time slots with distinct landing times. Pairing the remaining time slots bijectively with the unused landing times then completes the schedule.

As pointed out by K\'ezdy and Snevily \cite{KS}, the desired permutation may not exist for $k=n$. Thus Conjecture \ref{thm:main} is sharp if it is true. Actually, Hall~\cite{Hall} solved the  $k=n$ case in abelian groups by showing that, for any sequence $a_1,\ldots,a_n$ of not necessarily distinct elements of an abelian group $G$ of order $n$ satisfying the obvious necessary condition that $\sum_{i=1}^n a_i=0$, there are two permutations $\pi$ and $\sigma$ of elements of $G=\{g_1,\ldots,g_n\}$ such that $\pi(g_i)-\sigma(g_i)=a_i$, for all $1 \leq i \leq n$. Hall's result also covers the $k=n-1$ case (see \cite{KS}).
The first result studying Conjecture \ref{thm:main} was due to Alon~\cite{Alon} who solved the case where $n$ is prime.
K\'ezdy and Snevily~\cite{KS}
proved Conjecture~\ref{thm:main} for $2k\le n+1$. The result on restricted sumsets proved by Sun and Yeh~\cite{SY} also shows that Conjecture~\ref{thm:main} is true for $2k\le n+1$. Conjecture \ref{thm:main}  was
explicitly restated as Problem~7.5 in the paper by M\"uyesser and Pokrovskiy~\cite{MP}. The main result of this paper is the resolution of Conjecture \ref{thm:main}.
\begin{theorem}\label{main}
Conjecture \ref{thm:main} holds for all  $1\le k<n$.
\end{theorem}

 For a nontrivial finite abelian group $G$, let $p(G)$ denote the least
prime divisor of $|G|$. A related conjecture by Dasgupta, K\'arolyi, Serra, and
Szegedy~\cite{DKSS} asserts that for $1 \leq k <p(G)$, if  $a_1,\ldots,a_k$ are pairwise distinct elements of $G$, and  $b_1,\ldots,b_k$ are arbitrary elements of $G$, with repetitions allowed,    then there exists a permutation $\pi\in S_k$ such that  $a_1+b_{\pi(1)},\ldots,a_k+b_{\pi(k)}$ are pairwise distinct. If this conjecture is true, then Conjecture \ref{thm:main} holds whenever $k<p(n)$, where $p(n)$ denotes the smallest prime divisor of $n$. Hao and
Ning~\cite{HN} recently proved this conjecture. The specialization   to the set $\{1,\ldots,k\}$ and the sequence $a_1,\ldots,a_k$ in $\Zn$ gives  Conjecture  \ref{thm:main} for $k<p(n)$. This case already follows
from Corollary 1.8 of Feng, Sun and Xiang~\cite{FSX}.

The rest of this paper is organized as follows. In Section 2, we will introduce the reflection operation and necessary results. Theorem \ref{main} will be proved in Section 3.

\vspace{0.5cm}
\noindent
{\bf AI Declaration:} This paper originated from a series of discussions with a generative AI tool as the
authors worked through the paper \cite{BMPYP} around October 2026. These discussions led to the argument presented here.
The proof was independently checked and rewritten by the authors, who take full responsibility for the
manuscript. When we were finalizing this paper, we learned that Hou, Hu, and Wang   \cite{HHW}  proved Conjecture \ref{thm:main} independently using a different approach.

%
%

\section{Preliminaries}
Our proof of Theorem \ref{main} relies on the reflection operation.
The idea underlying the reflection operation can be traced back to the classical work of Hall \cite{Hall} on permutations of finite abelian groups with prescribed differences.  An equivalent formulation was independently obtained by Salzborn and Szekeres \cite{SS}, with applications to bus scheduling \cite{S}. Related techniques were later employed by del Lungo, Marini and Mori \cite{dMM} in their constructive proof of the Erd\H{o}s-Ginzburg-Ziv  theorem. A particularly transparent formulation of this idea appears in the proof of Ullman and Velleman \cite{UV} concerning differences of injections.

Notice that 	all sums are taken modulo $n$. We first introduce the notion of a realization.
\begin{definition}[A realization]
\label{def:realization}
Given a sequence $a_1,\ldots,a_m\in \Zn$, a realization   is a sequence
of pairs $(p_i,q_i)_{i=1}^m$ satisfying
\[
 q_i=p_i+a_i\qquad(1\le i\le m),
\]
where $p_1,\ldots,p_m$ are pairwise distinct and $q_1,\ldots,q_m$ are pairwise distinct.
\end{definition}
We  call $a_i$  an {\it input}, $p_i$  a {\it position}, and $q_i$  an {\it output} respectively. If we  write
\[
 H=\Zn\setminus\{p_1,\ldots,p_m\},\qquad
 R=\Zn\setminus\{q_1,\ldots,q_m\},
\]
then $H$ is the set  of unused positions and $R$ is the set of unused outputs, respectively.

For a realization and $h\in \Zn$,  let  $D_h$  be the \emph{reflection digraph} in which
\begin{equation}
\label{eq:reflection-graph}
 V(D_h)=\Zn,\qquad
 A(D_h)=\{(p_i,h-q_i):1\le i\le m\}.
\end{equation}
The {\it label} of an arc $p_i  \to h-q_i$ in $D_h$  is defined as $i$. 
We mention a few properties satisfied by the reflection digraph.

\begin{property}
(i) Every vertex in $D_h$  has  indegree and outdegree  at most one.

(ii) Every weakly connected component of $D_h$ is either a
directed path, or a directed cycle, or an isolated vertex. Loops are viewed as cycles of length one.

(iii) The set of vertices with outdegree zero is precisely
$H$, and the set of vertices with indegree zero is precisely
$h-R=\{h-z:z\in R\}$.
\end{property}

Note that part (i) follows from  the distinctness of $p_i$ and $q_i$. Part (i) implies Part (ii). Part (iii) follows from the definition of $D_h$.


Fix $h\in \Zn$ and a nontrivial directed path component $P$ of $D_h$.
 Let $D_h'$ be the digraph obtained from $D_h$ by reversing each arc in $P$.  Let $L(P)$ consist of the labels of  arcs of the path component $P$.
Define
\[
 (p'_i,q'_i)=
 \begin{cases}
   (h-q_i,h-p_i), & i\in L(P),\\
   (p_i,q_i),     & i\notin L(P).
 \end{cases}
\]

We have the following lemma.
\begin{lemma} \label{reflection}
(i) It holds that $(p_i',q_i')_{i=1}^m$ realizes the same  sequence and $D_h'$ is the corresponding reflection digraph.

(ii) The label of each arc is not changed.

(iii)
 Let $H$ and $R$ be sets of unused positions and outputs. Choose an occupied position
$v \in \Zn \setminus H$ and an unused output $z\in R$, and put $h=v+z$.
The weakly connected component of $D_h$ containing $v$ is a nontrivial directed path
starting at $v$ and ending at some $s\in H$. If we reverse each arc in this component, then the
sets of unused positions and unused outputs are
\begin{equation}
\label{eq:reflection-switch}
 H'=(H\setminus\{s\})\cup\{v\},\qquad
 R'=(R\setminus\{z\})\cup\{z+v-s\}.
\end{equation}
Moreover, $z+v-s\notin R$ and $R'\ne R$.

\end{lemma}

{\bf Proof:} For $i\in L(P)$,  the new arc is $h-q_i\to p_i$ and
$q'_i-p'_i=q_i-p_i=a_i$. This implies that the label of each arc is unchanged and Part (ii) is proved.  Reversing an entire path component keeps every
indegree and outdegree at most one. Thus  tails $p'_i$ are
distinct and heads $h-q'_i$ are also distinct. Thus the distinctness of $q_i'$ follows.
This proves (i).


For part~\textup{(iii)}, the vertex $v$ has outdegree one because it is
occupied. We claim $v$  has indegree zero. Otherwise,  $h-v=z$ is a used output, which is a contradiction  to $z\in R$. Thus the component containing $v$ is  a
nontrivial directed path, say
\[
 v=u_0\longrightarrow u_1\longrightarrow\cdots
 \longrightarrow u_\ell=s,\qquad \ell\ge1.
\]
As the outdegree  of $s$ is zero, we get $s\in H$. Before reflection,
the positions and outputs on this path are respectively
\[
 \{u_0,\ldots,u_{\ell-1}\},\qquad \textrm{ and } \qquad
 \{h-u_1,\ldots,h-u_\ell\}.
\]
After reflection,  they are respectively
\[
 \{u_1,\ldots,u_\ell\},\qquad \textrm{ and } \qquad
 \{h-u_0,\ldots,h-u_{\ell-1}\}.
\]
The reflection operation makes the position $v$ free and the position $s$ occupied. It also makes output
$h-v=z$ used  and output $h-s=z+v-s$ free. Thus
\eqref{eq:reflection-switch} follows. The freed output $h-s$ was used by the
last arc of the original path, so it does not belong to $R$. This implies that $R \neq R'$.  \hfill $\square$


\begin{lemma}
\label{lem:insertion}
Let $a_1,\ldots,a_k\in \Zn$, with repetitions allowed, and let
$I\subseteq \Zn$ satisfy $|I|\ge k+1$. There exist pairwise distinct
positions $p_1,\ldots,p_k\in I$ such that the outputs
\[
 q_i=p_i+a_i,\qquad 1\le i\le k,
\]
are pairwise distinct in $\Zn$.
\end{lemma}

\noindent
{\bf Proof:} We realize the first $j$ inputs,  with  $p_i \in I$ for each $1 \leq i \leq j$ inductively. The case $j=0$ is trivial.  Suppose $0\le j<k$
and $(p_i,q_i)_{i=1}^j$ realizes the first $j$ inputs, here $p_i \in I$.
There are at least
\[
 |I|-j\ge k+1-j\ge2
\]
unused positions in $I$. Choose two distinct unused positions $s,t \in I$ and set
\[
 h=a_{j+1}+s+t.
\]
We wish to use position $t$ for the  input $a_{j+1}$. Notice that the required output
is $t+a_{j+1}=h-s$.

In the reflection digraph $D_h$ corresponding to $(p_i,q_i)_{i=1}^j$, the unused position $s$ has outdegree zero.
Thus the component containing $s$ is a directed path $P$ ending at $s$. It is possible that the component is the
isolated vertex $s$. As each other vertex of $P$ has  outdegree one,  it is an  occupied position and belongs to $I$.  Together with $s \in I$, we get that $V(P)\subseteq I$. In addition, the vertex $t$ is outside $P$ and has outdegree zero.

After reversing all arcs in $P$, we let $(p_i',q_i')_{i=1}^j$ be the new realization for $a_1,\ldots,a_j$ and $D_h'$ be the corresponding reflection digraph.
By Lemma 1(i) and (ii), the resulting pairs still realize the first $j$ inputs, and each reversed arc retains its original label. When $P$ is an isolated vertex, the reflection operation  leaves the realization unchanged. 
 
 In $D_h'$, the vertex $s$ has indegree zero and thus the output
$h-s$ is unused. The position $t$ remains unused because it is outside $P$. We can therefore let
\[
 p_{j+1}'=t,\qquad q_{j+1}'=h-s=t+a_{j+1}.
\]
It is clear that  $p_1',\ldots, p_{j+1}'$  are pairwise distinct and $q_1',\ldots, q_{j+1}'$ are also pairwise distinct. Thus $(p_i',q_i')_{i=1}^{j+1}$ is a realization of the first $j+1$ inputs. After $k$ steps we obtain the required realization. \hfill $\square$


We next introduce the following theorem which will be used to prove our main theorem.
For $1\le r<n$ and $C\in\Zn$, let  $\Gamma_{r,n}^{C}$ be the $r$-uniform hypergraph with
vertex set $\Zn$ and
\begin{equation}
\label{eq:gamma}
 E\left(\Gamma_{r,n}^{C}\right)
 =\left\{R\subseteq\Zn:\ |R|=r,\quad
          \sum_{x\in R}x\in C+\{0,\ldots,r-1\}\right\}.
\end{equation}
An $(r-1)$-subset  of an edge is called a \emph{ridge}. A ridge
of an edge $R$ is \emph{private} in an $r$-family $\mathcal F$ if it is contained
in no other edge of $\mathcal F$. Our proof relies on the following theorem (see Lemma~4.7 in \cite{CMS}).

\begin{theorem}[Carter--Montoya--Staic]
\label{thm:CMS}
Every nonempty subfamily $\mathcal F\subseteq E(\Gamma_{r,n}^{C})$ has an
edge $R\in\mathcal F$ and an element $z\in R$ such that
$R\setminus\{z\}$ is private in $\mathcal F$.
\end{theorem}


\section{Proof of Theorem \ref{main}}
{\bf Proof of Theorem \ref{main}:}
Set
\[
 U=\{0,\ldots,n-k-1\},\qquad  I=\{n-k-1,\ldots,n-1\},\qquad  \mbox{and} \qquad
 a=\sum_{i=1}^k a_i.
\]
We first find a realization in which the set of unused positions is exactly $U$.
Since $|I|=k+1$,  by Lemma~\ref{lem:insertion}, there is a
realization with all $k$ positions in $I$ and exactly one position
$w\in I$ is unused. If $w=n-k-1$, then we have the desired realization. In the following, we assume $w>n-k-1$ and fix a choice of $w$.  For $v\in U$,  put
$H_v=\{w\}\cup(U\setminus\{v\})$. Let ${\mathcal F}_w$ consist of all sets $R$
such that there is some realization of the given sequence in $\Zn$ with $H_v$ as the set of  unused
positions for some $v\in U$ and  $R$  as the set of unused outputs.
The set ${\mathcal F}_w$ is nonempty as we can take  $v=n-k-1$.
Note that
every $R$ has size $r=n-k$. Let
 $$C=w+\frac{(r-1)(r-2)}{2}-a.$$
We consider the $r$-uniform hypergraph $\Gamma_{r,n}^{C}$ and aim to show $\mathcal F_w \subseteq E(\Gamma_{r,n}^{C})$.

Fix an arbitrary $ R\in\mathcal F_w$ and choose a realization $(p_i,q_i)_{i=1}^{k}$ with $H_v$ as the set of unused positions for some $v\in U$ and $R$ as the set of unused outputs.
Write $T=\sum_{x\in\Zn}x$ and note that
\[
 a=\sum_i q_i-\sum_i p_i
   =\left(T-\sum_{x\in R}x\right)
    -\left(T-\sum_{x\in H_v}x\right)
   =\sum_{x\in H_v}x-\sum_{x\in R}x.
\]
Therefore,
\begin{equation}
\label{eq:sum-conservation}
 \sum_{x\in R}x=\sum_{x\in H_v}x-a
 =w+\frac{r(r-1)}2-v-a
 =C+(r-1-v).
\end{equation}
Since
$0\le r-1-v\le r-1$, we have  $\varnothing\ne\mathcal F_w \subseteq E(\Gamma_{r,n}^{C}).$

If $r=1$, then $U=\{0\}$ and $H=\{w\}$. Consider a reflection with the occupied
position $v=0$ and any unused output.  Lemma~\ref{reflection}\textup{(iii)} gives $H'=U$ as desired.

Now assume $r\ge2$.  Theorem~\ref{thm:CMS} gives us an edge
$R\in\mathcal F_w$ and $z\in R$ with private ridge $R\setminus\{z\}$.
Take a realization with  $R$ as the set of unused outputs and $H_v$ as the set of unused positions for some $v \in U$.
The position $v$ is occupied and $z$ is an unused output. Let $h=v+z$ and $P$ be the directed path in $D_h$ starting at $v$. Let  $s\in H_v$ be the terminal vertex of $P$. We reverse arcs of $D_h$ in $P$.

 If $s \ne w$, then  Lemma~\ref{reflection}\textup{(iii)}  gives
\[
 H'=\{w\}\cup(U \setminus\{s\}),\qquad
 R'=(R\setminus\{z\})\cup\{z+v-s\}.
\]
 Observe that $R'\in\mathcal F_w$ because of the definition of $H'$. Lemma~\ref{reflection}\textup{(iii)}  gives $R'\ne R$. Now $R\setminus\{z\} \subset R'$. This is a contradiction since
$R\setminus\{z\}$ is private. Therefore, we obtain $s=w$ and $H'=U$, as
desired.

Consider a realization whose occupied positions are $n-k,\ldots,n-1$. Subtract $n-k-1$ from every position and every output. Since translation is a bijection of $\mathbb Z_n$,  the positions remain pairwise distinct and the outputs are also pairwise distinct. Moreover, the differences \(q_i-p_i=a_i\) are preserved. The resulting positions are precisely $1,\ldots,k$. For each $t\in [k]$, let $\pi(t)$ be the unique label $i$ whose translated position is $t$. Then $\pi$ is a permutation of $[k]$, and the outputs $t+a_{\pi(t)}$ are pairwise distinct. \hfill  $\square$

\vspace{0.5cm}
\noindent
{\bf Acknowledgement:} The second author first learned  Snevily's rearrangement conjecture from  Ron Graham around April 2014, while he was a postdoctoral researcher at the University of California, San Diego. The second author remains deeply grateful to Ron for introducing this problem and for their early discussions. In their initial attempts to tackle the conjecture, they wrote Maple programs together to search for permutations $\pi$ satisfying the required conditions, hoping to uncover patterns that might lead to a general solution. Returning to this problem has brought back fond memories of Ron's warmth, generosity, and infectious enthusiasm for mathematics. His remarkable ability to inspire others through the simple joy of sharing beautiful mathematical problems will always be remembered. It would have been a great pleasure to share the results of this paper with him. He is deeply missed.

\end{document}